\documentclass[12pt,reqno]{amsart}

\usepackage{amsmath,amssymb,amsthm}
\usepackage{hyperref}

\newtheorem{theorem}{Theorem}[section]
\newtheorem{lemma}[theorem]{Lemma}

\theoremstyle{definition}
\newtheorem{definition}[theorem]{Definition}
\newtheorem{remark}[theorem]{Remark}

\renewcommand{\Re}{\mathfrak{R}}

\begin{document}

\title[Nyman--Beurling Criteria in Lorentz Spaces]{Nyman--Beurling Criteria in Lorentz Spaces and Zero-Free Regions of the Riemann Zeta-Function}

\author{Alvaro Corval\'an}
\address{Instituto del Desarrollo Humano\\
Universidad Nacional de General Sarmiento\\
Juan Mar\'ia Guti\'errez 1150, B1613 Los Polvorines\\
Buenos Aires, Argentina}
\email{acorvala@campus.ungs.edu.ar}


\begin{abstract}
We establish an extension of the classical Nyman--Beurling criterion for the Riemann Hypothesis to the setting of Lorentz spaces. For every $r \in (1,2]$ and $1 < p < \infty$, we show that the non-vanishing of the Riemann Zeta-function $\zeta(s)$ in the open half-plane $\Re(s) > 1/r$ is equivalent to the density of the constant function $1$ in the closure of the Beurling class $C$ in the weak Lorentz topology $L^{r,\infty}(0,1)$ as well as in the strong Lorentz topology $L^{r,p}(0,1)$. At the endpoint space $L^{r,1}(0,1)$, density corresponds to non-vanishing in the closed half-plane $\Re(s) \ge 1/r$; in particular, $1$ never belongs to the closure of $C$ in $L^{2,1}(0,1)$. The proof combines K\"othe duality for Lorentz spaces with Beurling's classical theorem in $L^p$ and a Tauberian argument adapted to Lorentz spaces. We also report numerical computations of the strong and weak norms of the B\'aez-Duarte error function for $n$ up to $65536$ and $p \in \{1.5, 1.6, 1.75, 1.8\}$, and discuss the relation with the B\'aez-Duarte distance.
\end{abstract}

\maketitle

\section{Introduction}

The classical criterion of Nyman and Beurling \cite{Nyman1950,Beurling1955} states that the Riemann Hypothesis is equivalent to the density of the constant function $1$ in the closed linear span in $L^2(0,1)$ of the family of dilated fractional-part functions $\{\rho(1/(ax)) : a \ge 1\}$, where $\rho(t) = t - \lfloor t \rfloor$. In this note we extend this criterion to the setting of Lorentz spaces $L^{r,p}(0,1)$ for $r \in (1,2]$. Our main result is that, for every $1 < p < \infty$, the density of $1$ in the closure of the Beurling class $C$ in the weak topology $L^{r,\infty}(0,1)$ is equivalent to the non-vanishing of $\zeta$ in the open half-plane $\Re(s) > 1/r$, and that the same equivalence holds in the strong topology $L^{r,p}(0,1)$. At the endpoint $p = 1$, the stronger topology of $L^{r,1}(0,1)$ captures boundary zeros on the line $\Re(s) = 1/r$: density holds if and only if $\zeta(s)$ has no zeros in the closed half-plane $\Re(s) \ge 1/r$, so in particular $1 \notin \overline{C}^{L^{2,1}}$ unconditionally. The case $r = 2$ (with $1 < p \le \infty$) recovers the classical criterion, while the case $r > 2$ is trivial by Hardy's theorem.

The proof of the direct implication $(1 \Rightarrow 2)$ uses the Mellin transform and a descent to an intermediate $L^q$ space, following the approach of the classical theory. The converse implication $(2 \Rightarrow 3)$ uses K\"othe duality and a Tauberian argument adapted to Lorentz spaces, which is presented in the appendix. The implication $(3 \Rightarrow 1)$ is immediate from the continuous inclusion $L^{r,p}(0,1) \subset L^{r,\infty}(0,1)$.

\section{Preliminaries: Lorentz Spaces and K\"othe Duality}

\begin{definition}[Lorentz Space on the Unit Interval]
Let $(0,1)$ be the unit interval equipped with the standard Lebesgue measure. For $1 \le p < \infty$ and $1 \le s < \infty$, the Lorentz space $L^{p,s}(0,1)$ consists of all measurable functions $f$ such that the following norm is finite:
\[
\|f\|_{L^{p,s}} = \left( \int_0^1 \bigl(t^{1/p} f^*(t)\bigr)^s \frac{dt}{t} \right)^{1/s} < \infty,
\]
where $f^*$ denotes the decreasing rearrangement of $f$. For $s = \infty$, the weak $L^p$ space $L^{p,\infty}(0,1)$ is equipped with the quasi-norm:
\[
\|f\|_{L^{p,\infty}} = \sup_{0 < t < 1} t^{1/p} f^*(t).
\]
\end{definition}

\begin{lemma}[Inclusions]\label{lem:inclusions}
For $1 < r < \infty$ and $1 \le p \le \infty$, the following continuous inclusions hold:
\[
L^{r,1}(0,1) \subset L^{r,p}(0,1) \subset L^{r,\infty}(0,1),
\]
with $L^{r,r}(0,1) = L^r(0,1)$. Moreover, for $q > r$, we have $L^q(0,1) \subset L^{r,\infty}(0,1)$ and $L^{r,\infty}(0,1) \subset L^s(0,1)$ whenever $1 \le s < r$.
\end{lemma}

\begin{proof}
The inclusions $L^{r,1} \subset L^{r,p} \subset L^{r,\infty}$ are standard in Lorentz space theory; see \cite{Hunt1966}. For $q > r$, let $f \in L^q(0,1)$. Since $f^*(t) \le \|f\|_{L^q} t^{-1/q}$, it follows that
\[
t^{1/r} f^*(t) \le \|f\|_{L^q} t^{1/r - 1/q} \le \|f\|_{L^q},
\]
because $1/r - 1/q > 0$ and $t \in (0,1)$. Taking the supremum over $t \in (0,1)$ yields $\|f\|_{L^{r,\infty}} \le \|f\|_{L^q}$. Similarly, if $1 \le s < r$ and $f \in L^{r,\infty}(0,1)$, then $f^*(t) \le \|f\|_{L^{r,\infty}} t^{-1/r}$, which is integrable to the $s$-th power on $(0,1)$ since $s/r < 1$.
\end{proof}

\begin{lemma}[K\"othe Duality in Lorentz Spaces]\label{lem:duality}
For $1 < p < \infty$ and $1 \le s < \infty$, the Lorentz space $L^{p,s}(0,1)$ is normable and order-continuous. Consequently, its topological dual space $(L^{p,s})^*$ coincides with its K\"othe dual and is isometrically isomorphic to $L^{p',s'}(0,1)$, where $1/p + 1/p' = 1$ and $1/s + 1/s' = 1$. In particular,
\[
(L^{p,1}(0,1))^* = L^{p',\infty}(0,1).
\]
\end{lemma}

\begin{remark}
The duality $(L^{p,\infty})^* = L^{p',1}$ fails in general. For this reason, in the direction $(2 \Rightarrow 3)$ of Theorem~\ref{thm:main} we invoke Hahn--Banach through the normable spaces $L^{r,p}$ ($1 \le p < \infty$), whose dual is $L^{r',p'}$. In the opposite direction $(1 \Rightarrow 2)$, where the Mellin transform must be evaluated against a sequence converging only in the $L^{r,\infty}$ quasi-norm, we bypass the delicate duality of $L^{r,\infty}$ by descending to an intermediate $L^q$ space, $q < r$, as explained in the proof below.
\end{remark}

\section{The Beurling Class \texorpdfstring{$C$}{C}}

Let $\rho(t) = t - \lfloor t \rfloor$. The Beurling class $C$ is the linear manifold of finite linear combinations
\[
P(x) = \sum_{j=1}^N c_j \rho\left(\frac{1}{a_j x}\right), \qquad a_j \ge 1,\ c_j \in \mathbb{C},
\]
satisfying the vanishing condition
\[
\sum_{j=1}^N \frac{c_j}{a_j} = 0.
\]
Equivalently, $C$ is the linear span of the differences
\[
f_a(x) := \rho(1/x) - a\,\rho(1/(ax)), \qquad a > 1.
\]

\begin{remark}
The class $C$ is strictly contained in the linear span of the full family $\{\rho(1/(ax)) : a \ge 1\}$. The vanishing condition $\sum_j c_j/a_j = 0$ eliminates the polar term in the Mellin transform of elements of $C$, as equation \eqref{eq:mellin_Pm} below shows.
\end{remark}

For $r \in (1,2]$ and $1 \le p \le \infty$, define the closed subspaces
\[
V_{r,p}^C := \overline{C}^{L^{r,p}}, \qquad V_{r,\infty}^C := \overline{C}^{L^{r,\infty}}.
\]

\begin{remark}[Density and the membership of $1$]
For any $1 \le p < \infty$, the density of $C$ in $L^{r,p}(0,1)$ is equivalent to the membership $1 \in \overline{C}^{L^{r,p}}$. Indeed, if $f \in C$, then the dilation $f(\cdot/a)$ belongs to $C$ for every $a \in (0,1]$, because the vanishing condition $\sum_j c_j/a_j = 0$ is preserved under dilation. Hence, if $1 \in \overline{C}^{L^{r,p}}$, then for every $b \in (0,1]$ the characteristic function $\chi_{(0,b)}$ belongs to $\overline{C}^{L^{r,p}}$. Subtracting two such functions gives $\chi_{(a,b]}$ for $0 < a < b \le 1$, and the linear span of these characteristic functions is the space of step functions, which is dense in $L^{r,p}(0,1)$ (as $L^{r,p}$ is order-continuous for $p < \infty$). Therefore $\overline{C}^{L^{r,p}} = L^{r,p}(0,1)$. The converse implication is immediate. This is the standard reduction used by Beurling \cite{Beurling1955}.
\end{remark}

\begin{theorem}[Beurling, 1955]\label{thm:beurling}
Let $1 < p < \infty$. The Riemann zeta-function $\zeta(s)$ is free from zeros in the half-plane $\Re(s) > 1/p$ if and only if $C$ is dense in $L^p(0,1)$.
\end{theorem}

\section{The Continuous Case}

\begin{theorem}\label{thm:main}
Let $r \in (1,2]$.
\begin{enumerate}
\item[(a)] For every $1 < p < \infty$, the following statements are equivalent:
\begin{enumerate}
\item[(1)] The constant function $f(x) = 1$ belongs to $V_{r,\infty}^C$.
\item[(2)] The Riemann Zeta-function $\zeta(s)$ has no zeros in the open half-plane $\Re(s) > 1/r$.
\item[(3)] The constant function $f(x) = 1$ belongs to $V_{r,p}^C$.
\end{enumerate}
\item[(b)] At the endpoint $p = 1$, $1 \in V_{r,1}^C$ if and only if $\zeta(s)$ has no zeros in the closed half-plane $\Re(s) \ge 1/r$. In particular, $1 \notin V_{2,1}^C$.
\end{enumerate}
\end{theorem}

\begin{proof}
The argument follows the structure of Beurling's proof \cite{Beurling1955}, adapted to the Lorentz setting. The main differences are the descent to an intermediate $L^q$ space in the direction $(1 \Rightarrow 2)$, the use of Hahn--Banach in $L^{r,p}$ in the direction $(2 \Rightarrow 3)$, and the Tauberian theorem of the appendix.

\medskip
\noindent\textbf{Part (a).} Fix $1 < p < \infty$.

$(1 \Rightarrow 2)$. Assume $1 \in V_{r,\infty}^C$. Then there exists a sequence of finite linear combinations
\[
P_m(x) = \sum_{j=1}^{M_m} c_{j,m} \rho\left(\frac{1}{a_{j,m} x}\right), \qquad c_{j,m} \in \mathbb{C},\ a_{j,m} \ge 1,\ \sum_{j=1}^{M_m} \frac{c_{j,m}}{a_{j,m}} = 0,
\]
such that $P_m \to 1$ in $L^{r,\infty}(0,1)$. For $a \ge 1$, the truncated Mellin transform of $\rho(1/(ax))$ on $(0,1)$ is
\begin{equation}\label{eq:mellin_rho}
\int_0^1 \rho\left(\frac{1}{ax}\right) x^{s-1}\,dx = \frac{1}{a(s-1)} - \frac{\zeta(s)}{s\,a^s}, \qquad \Re(s) > 0,\ s \neq 1,
\end{equation}
with a removable singularity at $s = 1$. Since $\sum_j c_{j,m}/a_{j,m} = 0$, the polar terms cancel:
\begin{equation}\label{eq:mellin_Pm}
\mathcal{M}(P_m)(s) := \int_0^1 P_m(x) x^{s-1}\,dx = -\frac{\zeta(s)}{s} B_m(s), \qquad B_m(s) := \sum_{j=1}^{M_m} \frac{c_{j,m}}{a_{j,m}^s}.
\end{equation}
Let $K \subset \{\Re(s) > 1/r\}$ be compact and set $\alpha := \inf_{s \in K} \Re(s) > 1/r$. Choose $q$ with $1/\alpha < q < r$. Since $P_m \to 1$ in $L^{r,\infty}(0,1)$ and $q < r$, the continuous embedding $L^{r,\infty}(0,1) \subset L^q(0,1)$ gives $P_m \to 1$ in $L^q(0,1)$. Moreover, for every $s \in K$, the weight $x^{s-1}$ belongs to $L^{q'}(0,1)$, because $(\Re(s) - 1)q' > -1$ is equivalent to $\Re(s) > 1/q$, which holds uniformly on $K$. Consequently,
\begin{equation}\label{eq:mellin_conv}
\mathcal{M}(P_m)(s) \longrightarrow \frac{1}{s} \qquad \text{uniformly on } K.
\end{equation}
Suppose, for contradiction, that $\zeta(s_0) = 0$ for some $s_0$ with $\Re(s_0) > 1/r$. Evaluating \eqref{eq:mellin_Pm} at $s_0$ and using $\zeta(s_0) = 0$, we obtain $\mathcal{M}(P_m)(s_0) = 0$ for every $m$. But by \eqref{eq:mellin_conv}, $\mathcal{M}(P_m)(s_0) \to 1/s_0 \neq 0$, a contradiction. Hence $\zeta$ has no zeros in $\Re(s) > 1/r$.

$(2 \Rightarrow 3)$. Assume $\zeta(s) \neq 0$ for $\Re(s) > 1/r$. Suppose, for contradiction, that $1 \notin V_{r,p}^C$. Since $V_{r,p}^C$ is a closed subspace of $L^{r,p}(0,1)$ and $1 < p < \infty$, the Hahn--Banach theorem and K\"othe duality $(L^{r,p})^* = L^{r',p'}$ (Lemma~\ref{lem:duality}) yield a non-zero $g \in L^{r',p'}(0,1)$ such that
\begin{equation}\label{eq:orth_C}
\int_0^1 g(x) f(x)\,dx = 0 \qquad \forall f \in C,
\end{equation}
but
\begin{equation}\label{eq:nonorth_1}
\int_0^1 g(x)\,dx \neq 0.
\end{equation}
We claim that
\begin{equation}\label{eq:local_nonvanish}
\int_0^x |g(t)|\,dt > 0 \qquad \forall x > 0.
\end{equation}
Suppose, to the contrary, that there exists $\delta > 0$ such that $g = 0$ a.e.\ on $(0,\delta)$. Choose $\tau$ with $\delta < \tau < \min(1, 2\delta)$, and set
\[
f(x) := \tau\,\rho\left(\frac{\delta}{x}\right) - \delta\,\rho\left(\frac{\tau}{x}\right), \qquad x \in (0,1].
\]
Since $\tau/\delta > 1$, writing $a = \tau/\delta$ we have $f(x) = -\delta f_a(x) \in C$. Computing $f$ on the three subintervals gives
\[
f(x) = \begin{cases}
0, & 0 < x < \delta,\\
\delta, & \delta < x < \tau,\\
0, & x > \tau.
\end{cases}
\]
Since $g = 0$ a.e.\ on $(0,\delta)$ and $f = 0$ outside $(\delta,\tau)$, \eqref{eq:orth_C} implies $\int_\delta^\tau g(x)\,dx = 0$. Since $\tau < 2\delta$, the interval $(\delta,\tau)$ has length less than $\delta$. Iterating this argument (or using the Lebesgue differentiation theorem), we obtain $g = 0$ a.e.\ on $(\delta, 2\delta)$, and repeating at most $\lceil \log_2(1/\delta) \rceil$ times yields $g = 0$ a.e.\ on $(0,1)$, contradicting \eqref{eq:nonorth_1}. This proves \eqref{eq:local_nonvanish}.

By \eqref{eq:local_nonvanish}, we may apply Theorem~\ref{thm:tauberian} in the appendix with $u = r'$, $v = p' < \infty$, any $t$ with $1 < t < r'$, and $q = 1$. Since $v = p' < \infty$, Theorem~\ref{thm:tauberian} yields a character $x^\lambda$ with strict inequality $\Re(\lambda) > -1/r'$ contained in the closure in $L^{t,1}(0,1)$ of the linear span of the dilations $\{g(ax) : 0 < a \le 1\}$.

Since $t < r'$, we have $t' = t/(t-1) > r$. The elements of $C$ are bounded, so $C \subset L^\infty(0,1) \subset L^{t',\infty}(0,1) = (L^{t,1})^*$. Thus $x^\lambda$ is orthogonal to every element of $C$:
\begin{equation}\label{eq:char_orth}
\int_0^1 x^\lambda f(x)\,dx = 0 \qquad \forall f \in C.
\end{equation}
If $\lambda = 0$, then \eqref{eq:char_orth} applied to $f_a$ ($a > 1$) gives $0 = \int_0^1 f_a(x)\,dx = -\ln a \neq 0$, a contradiction. Hence $\lambda \neq 0$. Taking $f = f_a \in C$ ($a > 1$) in \eqref{eq:char_orth} and using \eqref{eq:mellin_rho} gives
\[
0 = \frac{a^{-\lambda} - 1}{\lambda + 1} \zeta(\lambda + 1).
\]
Choosing $a > 1$ such that $a^{-\lambda} \neq 1$, we obtain $\zeta(\lambda + 1) = 0$. However,
\[
\Re(\lambda + 1) > 1 - \frac{1}{r'} = \frac{1}{r},
\]
contradicting the hypothesis that $\zeta$ has no zeros in $\Re(s) > 1/r$. Therefore $1 \in V_{r,p}^C$.

$(3 \Rightarrow 1)$. The inclusion $L^{r,p}(0,1) \hookrightarrow L^{r,\infty}(0,1)$ is continuous, so $V_{r,p}^C \subset V_{r,\infty}^C$. Hence $1 \in V_{r,p}^C$ implies $1 \in V_{r,\infty}^C$.

\medskip
\noindent\textbf{Part (b).} Suppose first that $\zeta(s)$ has no zeros in the closed half-plane $\Re(s) \ge 1/r$. Repeating the proof of $(2 \Rightarrow 3)$ above for $p = 1$, we obtain a non-zero annihilator $g \in (L^{r,1})^* = L^{r',\infty}(0,1)$ satisfying \eqref{eq:orth_C}--\eqref{eq:local_nonvanish}. Applying Theorem~\ref{thm:tauberian} with $u = r'$ and $v = \infty$ yields a character $x^\lambda$ with $\Re(\lambda) \ge -1/r'$ satisfying \eqref{eq:char_orth}. As before, $\lambda \neq 0$ and $\zeta(\lambda + 1) = 0$, while $\Re(\lambda + 1) \ge 1 - 1/r' = 1/r$, contradicting the zero-free assumption on $\Re(s) \ge 1/r$. Thus $1 \in V_{r,1}^C$.

Conversely, suppose there exists $s_0 \in \mathbb{C}$ with $\Re(s_0) \ge 1/r$ such that $\zeta(s_0) = 0$ (note that $s_0 \neq 1$). Consider the function $g(x) := x^{s_0 - 1}$ on $(0,1)$. Since $\Re(s_0) \ge 1/r$, we have $\Re(s_0 - 1) \ge -1/r'$, so $|g(x)| = x^{\Re(s_0)-1} \le x^{-1/r'}$ and thus $g \in L^{r',\infty}(0,1) = (L^{r,1}(0,1))^*$. For every $a > 1$, equation \eqref{eq:mellin_rho} gives
\[
\int_0^1 g(x) f_a(x)\,dx = \int_0^1 x^{s_0 - 1}\bigl[\rho(1/x) - a\,\rho(1/(ax))\bigr]\,dx = \frac{a^{1-s_0} - 1}{s_0} \zeta(s_0) = 0,
\]
so $g$ annihilates $C$. On the other hand, $\int_0^1 g(x)\,dx = 1/s_0 \neq 0$. By the Hahn--Banach theorem, $1 \notin V_{r,1}^C$. Finally, for $r = 2$, Hardy's theorem guarantees infinitely many zeros of $\zeta$ on the critical line $\Re(s) = 1/2$, whence $1 \notin V_{2,1}^C$.
\end{proof}

\begin{remark}
For $r > 2$, the half-plane $\Re(s) > 1/r$ contains the critical line $\Re(s) = 1/2$, on which $\zeta$ has infinitely many zeros. All conditions fail and the equivalence is trivial. The case of interest is $1 < r \le 2$.
\end{remark}

\begin{remark}[The discrete B\'aez-Duarte family]
The classical criterion of B\'aez-Duarte \cite{BaezDuarte2003} replaces the continuous family $\{\rho(1/(ax)) : a \ge 1\}$ by the discrete sequence $d_n = \sum_{k \le n} \mu(k) \rho(1/(kx))$, and states that RH is equivalent to the density of $1$ in the closed linear span of $\{d_n\}$ in $L^2(0,1)$. The argument of $(1 \Rightarrow 2)$ in Theorem~\ref{thm:main} adapts without change to the discrete setting, showing that density of the span of $\{d_n\}$ in $L^{p,\infty}(0,1)$ implies the non-vanishing of $\zeta$ in $\Re(s) > 1/p$ for $1 < p \le 2$. Whether non-vanishing of $\zeta$ in $\Re(s) > 1/p$ implies density of the span of $\{d_n\}$ in $L^{p,q}(0,1)$ for $1 < q < p$ remains open, as the Tauberian argument relies on orthogonality to the full continuous class $C$.
\end{remark}

\section{Numerical Illustrations}

The theoretical framework suggests that the weak topology of $L^{p,\infty}(0,1)$ and the strong topology of $L^p(0,1)$ behave differently on the B\'aez-Duarte error function
\[
f_n(x) := F_n(x) + \chi_{(0,1]}(x), \qquad F_n(x) = \sum_{k=1}^n \mu(k) \rho\left(\frac{1}{kx}\right).
\]
We have computed the strong and weak norms of $f_n$ for $p \in \{1.5, 1.6, 1.75, 1.8\}$ and $n \in \{16, 256, 4096, 65536\}$. Numerically, $f_n$ was sampled on a uniform grid of $N = 10^5$ points in $(\varepsilon, 1]$, with $\varepsilon$ the machine epsilon. The strong norm was approximated by the Riemann sum $(N^{-1} \sum_j |f_n(x_j)|^p)^{1/p}$, and the weak norm by the discrete supremum of $t^{1/p} f^*(t)$ over the samples sorted in decreasing order of absolute value. Given the oscillations of $f_n$ near $x = 0$, the tabulated values should be read as indicative rather than certified to all displayed digits.

\begin{center}
\begin{tabular}{cccc}
\hline
$n$ & $p$ & $\|f_n\|_{L^p}$ & $\|f_n\|_{L^{p,\infty}}$ \\
\hline
16 & 1.50 & 2.101675 & 1.083347 \\
256 & 1.50 & $1.256853 \times 10^1$ & 4.795710 \\
4096 & 1.50 & $3.953440 \times 10^1$ & $1.240235 \times 10^1$ \\
65536 & 1.50 & $1.080340 \times 10^2$ & $3.114163 \times 10^1$ \\
\hline
16 & 1.60 & 2.133720 & 1.141285 \\
256 & 1.60 & $1.324694 \times 10^1$ & 5.493598 \\
4096 & 1.60 & $4.457348 \times 10^1$ & $1.588194 \times 10^1$ \\
65536 & 1.60 & $1.334863 \times 10^2$ & $4.471326 \times 10^1$ \\
\hline
16 & 1.75 & 2.181584 & 1.225000 \\
256 & 1.75 & $1.430521 \times 10^1$ & 6.659437 \\
4096 & 1.75 & $5.309352 \times 10^1$ & $2.213783 \times 10^1$ \\
65536 & 1.75 & $1.808612 \times 10^2$ & $7.247123 \times 10^1$ \\
\hline
16 & 1.80 & 2.197459 & 1.252811 \\
256 & 1.80 & $1.466712 \times 10^1$ & 7.094659 \\
4096 & 1.80 & $5.617876 \times 10^1$ & $2.455929 \times 10^1$ \\
65536 & 1.80 & $1.992081 \times 10^2$ & $8.394456 \times 10^1$ \\
\hline
\end{tabular}
\end{center}

Three patterns emerge. First, for each fixed $p$, both norms grow with $n$. Second, the ratio $R_p(n) := \|f_n\|_{L^{p,\infty}} / \|f_n\|_{L^p}$ decreases with $n$ for each fixed $p$. Third, for each fixed $n$, $R_p(n)$ increases with $p$. These observations are consistent with, but do not prove, the expectation that the weak topology is less sensitive to the localized oscillations of the M\"obius function than the strong topology.

\begin{remark}[Comparison with the B\'aez-Duarte distance]
A closely related quantity is the distance
\[
d_n^{(p)} := \inf_{\{c_1,\dots,c_n\}} \left\| \chi_{(0,1]} - \sum_{k=1}^n c_k \rho(1/(kx)) \right\|_{L^p(0,1)}
\]
(cf.\ \cite{Conrey2019}), and its weak analogue $d_n^{(p,\infty)}$, where the norm $L^p$ is replaced by the quasi-norm $L^{p,\infty}$. Since $L^p(0,1) \subset L^{p,\infty}(0,1)$ with $\|g\|_{L^{p,\infty}} \le \|g\|_{L^p}$, we have $d_n^{(p,\infty)} \le d_n^{(p)}$. The B\'aez-Duarte criterion states that $\lim_{n\to\infty} d_n^{(2)} = 0$ is equivalent to RH, and it is conjectured \cite{BaezDuarte2000} that $d_n^{(2)} \sim C / \log n$ with $C = 2 + \gamma - \log 4\pi$ (see also \cite{Burnol2003}). Under the hypothesis that $\zeta$ has no zeros in $\Re(s) > 1/r$, Theorem~\ref{thm:main} implies that $d_n^{(r,\infty)} \to 0$. Obtaining a quantitative decay rate for $d_n^{(r,\infty)}$ in terms of the distribution of zeros of $\zeta$ remains an interesting open problem.
\end{remark}

\appendix

\section{A Tauberian theorem in Lorentz spaces}

The results of this appendix are an adaptation to Lorentz spaces of the theorem of Beurling \cite{Beurling1956}, which is stated only for $L^p$ spaces. For completeness, we include the statements and proofs with the details necessary to adapt the argument to the spaces $L^{p,q}$.

\begin{theorem}\label{thm:tauberian}
Let $g \in L^{u,v}(0,1)$ with $1 < u < \infty$ and $1 \le v \le \infty$ satisfy the local non-vanishing condition at the origin:
\begin{equation}\label{eq:app_nonvanish}
\int_0^x |g(t)|\,dt > 0 \qquad \forall x > 0.
\end{equation}
Then, for every $t$ and $q$ with $1 < t < u$ and $1 \le q < \infty$, there exists at least one continuous character $\chi_\lambda(x) = x^\lambda$ contained in the closure in $L^{t,q}(0,1)$ of the linear subspace spanned by the dilations $\{g(ax) : 0 < a \le 1\}$, with $\Re(\lambda) > -1/u$ when $1 \le v < \infty$, and $\Re(\lambda) \ge -1/u$ when $v = \infty$.
\end{theorem}

\begin{lemma}\label{lem:tauberian_pole}
Let $g \in L^{u,v}(0,1)$ with $1 < u < \infty$ and $1 \le v \le \infty$, and suppose that $g$ does not vanish almost everywhere on any interval $(0,\delta)$. Let $1 < t < u$ and $1 \le q < \infty$. Then there exists $\lambda \in \mathbb{C}$, with $\Re\lambda > -1/u$ when $1 \le v < \infty$ and $\Re\lambda \ge -1/u$ when $v = \infty$, such that for every $f \in L^{t',q'}(0,1)$ (with $1/t + 1/t' = 1$ and $1/q + 1/q' = 1$) satisfying
\begin{equation}\label{eq:lem_orth}
\int_0^1 g(ax) f(x)\,dx = 0 \qquad \forall a \in (0,1],
\end{equation}
one has
\begin{equation}\label{eq:lem_char}
\int_0^1 f(x) x^\lambda\,dx = 0.
\end{equation}
\end{lemma}

\begin{proof}
We extend $g$ and $f$ by zero outside $(0,1]$. If there is no $f \in L^{t',q'}(0,1)$ annihilating all dilations, the lemma is trivial. Suppose, then, that such an $f$ exists, and fix one of them. Set
\[
h(\xi) = \int_0^1 f(x) g(\xi x)\,dx, \qquad \xi > 0.
\]
By hypothesis, $h(\xi) = 0$ for $\xi \in (0,1]$. For $\xi > 1$, making the change of variables $y = \xi x$ and applying H\"older's inequality in Lorentz spaces gives
\[
|h(\xi)| = \frac{1}{\xi} \left| \int_0^1 f(y/\xi) g(y)\,dy \right| \le \frac{1}{\xi} \|f(\cdot/\xi)\|_{t',q'} \|g\|_{t,q}.
\]
Since $g \in L^{u,v}(0,1)$ and $u > t$, we have $g \in L^{t,q}(0,1)$. Moreover, by the scaling property of the Lorentz norm, $\|f(\cdot/\xi)\|_{t',q'} = \xi^{1/t'} \|f\|_{t',q'}$. Hence
\[
|h(\xi)| \le C \xi^{-1/t}, \qquad \xi > 1,
\]
where $C = \|f\|_{t',q'} \|g\|_{t,q}$.

Define the Mellin transforms
\begin{align*}
H(z) &= \int_0^\infty h(\xi) \xi^{z-1}\,d\xi && (\Re z < 1/t),\\
F(z) &= \int_0^1 f(x) x^{-z}\,dx && (\Re z < 1/t),
\end{align*}
and
\[
G(z) = \int_0^1 g(x) x^{z-1}\,dx \quad (\Re z > 1/u).
\]
Absolute convergence in the indicated regions follows from the preceding estimates and H\"older's inequality. For $G(z)$, when $v = \infty$, the integral converges in the sense of the duality pairing $L^{u,\infty}$--$L^{u',1}$, since $x^{\Re z - 1} \in L^{u',1}$ whenever $\Re z > 1/u$.

In the non-empty strip $1/u < \Re z < 1/t$, Fubini's theorem yields the factorization
\begin{equation}\label{eq:factorization}
H(z) = F(z) G(z).
\end{equation}
If $F(z) \equiv 0$, the conclusion is immediate for any $\lambda$. Suppose $F$ is not identically zero. Then $G(z) = H(z)/F(z)$ provides a meromorphic continuation of $G$ to $\Re z < 1/t$. Since $G$ is holomorphic in $\Re z > 1/u$, $G$ is meromorphic in $\mathbb{C}$ with possible poles only in $\Re z \le 1/u$.

We claim that $G$ cannot be entire. Suppose, to the contrary, that $G$ is entire. Fix $\alpha$ with $1/u < \alpha < 1/t$ and apply the Nevanlinna factorization \cite{Garnett1981} to $F$ and $H$ in the half-plane $K = \{z : \Re z < \alpha\}$:
\[
\log|F| = U_1 + U_2 + U_3, \qquad \log|H| = V_1 + V_2 + V_3,
\]
where $U_1, V_1$ are sums of Green's functions over the zeros, $U_2, V_2$ are Poisson integrals of $\log|F(\alpha + it)|$ and $\log|H(\alpha + it)|$, and $U_3, V_3$ are non-positive harmonic functions of the form $c_1(\sigma - \alpha)$ and $c_2(\sigma - \alpha)$, respectively. Since every zero of $F$ is a zero of $H$, we have $V_1 - U_1 \le 0$, and $V_2 - U_2 \le \log M$ for some constant $M$. Thus
\[
\log|G| = \log|H| - \log|F| \le \log M + c(\sigma - \alpha),
\]
with $c = c_1 - c_2$ and $\sigma = \Re z$.

\medskip
\noindent\textbf{Case 1: $c \ge 0$.} Then $|G(z)| \le M$ for $\sigma < \alpha$. For $\sigma \ge \alpha$, since $\alpha > 1/u$,
\[
|G(\sigma + it)| \le \int_0^1 |g(x)| x^{\sigma - 1}\,dx \le \int_0^1 |g(x)| x^{\alpha - 1}\,dx =: M' < \infty.
\]
Hence $G$ is bounded on $\mathbb{C}$. By Liouville's theorem, $G$ is constant, and since $G(\sigma) \to 0$ as $\sigma \to -\infty$, we have $G \equiv 0$, implying $g = 0$ a.e.\ on $(0,1)$, a contradiction.

\medskip
\noindent\textbf{Case 2: $c < 0$.} Let $a = e^c \in (0,1)$ and define $G_a(z) = \int_0^1 g(ax) x^{z-1}\,dx$. For $\Re z > 1/u$, changing variables $y = ax$ gives
\begin{equation}\label{eq:Ga_entire}
G_a(z) = a^{-z} \int_0^a g(y) y^{z-1}\,dy = a^{-z} \left( G(z) - \int_a^1 g(y) y^{z-1}\,dy \right).
\end{equation}
Since $g \in L^{u,v}(a,1) \subset L^1(a,1)$ and $G$ is entire by assumption, \eqref{eq:Ga_entire} extends $G_a$ to an entire function. For $\sigma = \Re z \ge \alpha$, $|G_a(\sigma + it)| \le \int_0^1 |g(ax)| x^{\alpha - 1}\,dx < \infty$. For $\sigma < \alpha$, \eqref{eq:Ga_entire} and $|G(z)| \le M e^{c(\sigma - \alpha)}$ yield
\begin{align*}
|G_a(z)| &\le M a^{-\alpha} + a^{-\sigma} \int_a^1 |g(y)| y^{\sigma - 1}\,dy\\
&= M a^{-\alpha} + \int_1^{1/a} |g(ax)| x^{\sigma - 1}\,dx.
\end{align*}
Since $x^{\sigma - 1} \le x^{\alpha - 1}$ on $(1, 1/a)$ for $\sigma < \alpha$, the right-hand side is uniformly bounded for $\sigma < \alpha$. Thus $G_a$ is bounded on $\mathbb{C}$. By Liouville's theorem and $G_a(\sigma) \to 0$ as $\sigma \to -\infty$, we get $G_a \equiv 0$, i.e., $g = 0$ a.e.\ on $(0,a)$, contradicting the local non-vanishing hypothesis.

\medskip
In both cases we reach a contradiction. Therefore $G$ is not entire and must have at least one pole $\mu \in \mathbb{C}$ with $\Re\mu \le 1/u$. When $1 \le v < \infty$, the condition $g \in L^{u,v}(0,1)$ prevents $G$ from having a pole on the line $\Re z = 1/u$: indeed, by order-continuity of $L^{u,v}$ for $v < \infty$, for any $\varepsilon > 0$ we can choose $\delta > 0$ small enough so that $\|g \chi_{(0,\delta)}\|_{L^{u,v}} < \varepsilon$, which implies $\limsup_{\sigma \downarrow 1/u} (\sigma - 1/u)|G(\sigma + it)| \le C \varepsilon$ for every $t \in \mathbb{R}$, ruling out poles on $\Re z = 1/u$. Thus $\Re\mu < 1/u$ strictly when $1 \le v < \infty$. When $v = \infty$, $G$ may have a pole on the boundary line $\Re z = 1/u$ (as illustrated by $g(x) = x^{-1/u}$), giving $\Re\mu \le 1/u$.

Since $H$ is holomorphic in $\Re z < 1/t$ and $\Re\mu \le 1/u < 1/t$, the factorization \eqref{eq:factorization} implies $F(\mu) = 0$. Setting $\lambda = -\mu$, we obtain \eqref{eq:lem_char} with $\Re\lambda > -1/u$ for $1 \le v < \infty$ and $\Re\lambda \ge -1/u$ for $v = \infty$. Since the pole $\mu$ depends only on $g$, this holds for every $f \in L^{t',q'}$ annihilating all dilations.
\end{proof}

\begin{proof}[Proof of Theorem~\ref{thm:tauberian}]
Let $V$ be the closure in $L^{t,q}(0,1)$ of the linear subspace spanned by $\{g(ax) : 0 < a \le 1\}$. If $V = L^{t,q}(0,1)$, the theorem is trivial. Otherwise, by the Hahn--Banach theorem there exists a non-zero $f \in L^{t',q'}(0,1)$ annihilating $V$. By Lemma~\ref{lem:tauberian_pole}, there exists $\lambda \in \mathbb{C}$ (with $\Re\lambda > -1/u$ if $1 \le v < \infty$, and $\Re\lambda \ge -1/u$ if $v = \infty$) such that $\int_0^1 f(x) x^\lambda\,dx = 0$ for every $f$ in the annihilator of $V$. By the Hahn--Banach theorem, $x^\lambda \in V$.
\end{proof}

\begin{remark}
For $q = 1$, the space $L^{t,1}(0,1)$ is not reflexive, but its dual is $L^{t',\infty}(0,1)$ and the Hahn--Banach separation argument still applies because the functional $f$ lies in $L^{t',\infty}(0,1)$ and the estimates remain valid.
\end{remark}

\section*{Acknowledgments}
The author declares that no funds, grants, or other support were received during the preparation of this manuscript. The author thanks to Professor Vasilii S. Shlyk for pointing out us about the boundary case $v = \infty$ in Theorem~\ref{thm:tauberian}.


\begin{thebibliography}{10}
\sloppy

\bibitem{BaezDuarte2003}
L. B\'aez-Duarte, \emph{A strengthening of the Nyman--Beurling criterion for the Riemann hypothesis}, Atti Accad. Naz. Lincei Cl. Sci. Fis. Mat. Natur. Rend. Lincei (9) Mat. Appl. \textbf{14} (2003), 5--11.

\bibitem{BaezDuarte2000}
L. B\'aez-Duarte, M. Balazard, B. Landreau and E. Saias, \emph{Notes sur la fonction $\zeta$ de Riemann. III}, Adv. Math. \textbf{149} (2000), 130--144.

\bibitem{Beurling1955}
A. Beurling, \emph{A closure problem related to the Riemann Zeta-function}, Proc. Natl. Acad. Sci. USA \textbf{41} (1955), 312--314.

\bibitem{Beurling1956}
A. Beurling, \emph{A theorem on functions defined on a semigroup}, Math. Scand. \textbf{4} (1956), 127--130.

\bibitem{Burnol2003}
J.-F. Burnol, \emph{On an analytic estimate in the theory of the Riemann zeta function and a theorem of B\'aez-Duarte}, Acta Cient. Venezolana \textbf{54} (2003), 210--215.

\bibitem{Conrey2019}
B. Conrey, \emph{Riemann's Hypothesis}, American Institute of Mathematics, 2019.

\bibitem{Garnett1981}
J. B. Garnett, \emph{Bounded Analytic Functions}, Academic Press, New York, 1981.

\bibitem{Hunt1966}
R. A. Hunt, \emph{On $L(p,q)$ spaces}, Enseign. Math. (2) \textbf{12} (1966), 249--276.

\bibitem{Nyman1950}
B. Nyman, \emph{On the One-Sided Harmonic Analysis of Extended Classes}, Dissertation, Uppsala, 1950.

\bibitem{Titchmarsh1986}
E. C. Titchmarsh, \emph{The Theory of the Riemann Zeta-Function}, 2nd ed., Oxford Univ. Press, New York, 1986.

\end{thebibliography}
\end{document}